\documentclass[11pt,a4paper,reqno]{amsart}

\usepackage[T1]{fontenc}
\usepackage{lmodern}
\usepackage{amsmath,amssymb}
\usepackage[margin=30mm]{geometry}
\usepackage{graphicx}
\usepackage{microtype}
\usepackage[hidelinks,breaklinks]{hyperref}
\hypersetup{
  pdftitle={On natural extensions in best-response dynamics},
  pdfauthor={Maciej S. Wrona}
}

\theoremstyle{plain}
\newtheorem{theorem}{Theorem}[section]
\newtheorem{corollary}[theorem]{Corollary}
\newtheorem{proposition}[theorem]{Proposition}
\theoremstyle{definition}
\newtheorem{example}[theorem]{Example}
\newtheorem{remark}[theorem]{Remark}
\newtheorem{question}[theorem]{Question}
\numberwithin{equation}{section}

\newcommand{\PP}{\mathcal P}
\newcommand{\NN}{\mathbb N}
\newcommand{\ZZ}{\mathbb Z}
\newcommand{\Fix}{\operatorname{Fix}}
\newcommand{\htop}{h_{\mathrm{top}}}
\newcommand{\norm}[1]{\left\lVert#1\right\rVert}
\newcommand{\wLambda}{\widehat\Lambda}
\newcommand{\wz}{\widehat z}

\allowdisplaybreaks[1]
\date{}

\begin{document}

\title[On natural extensions in best-response dynamics]
  {On natural extensions in best-response dynamics}
\author[M. S. Wrona]{Maciej S. Wrona}
\address{Institute of Applied Mathematics and Mechanics\\
  University of Warsaw\\
  Banacha 2, 02-097 Warszawa (Poland)}
\email{ms.wrona@uw.edu.pl}

\begin{abstract}
We study partial best-response dynamics in nonatomic games. For continuous
response maps and the revision rate $1/2<\lambda<1$, our main theorem realizes the natural
extension of each compact invariant mean subsystem by an explicit,
injective encoding of complete mean histories as action distributions.
For all $0<\lambda\leq1$, the distributional and mean maps have equal
topological entropy, and their periodic points correspond bijectively.
\end{abstract}

\maketitle

\section{Introduction and model}

Barge and Martin~\cite{BargeMartin} proved that the inverse limit of
every continuous interval map can be realized as a global attractor of
a plane homeomorphism, with dynamics conjugate to the natural-extension
shift. We study a realization problem in a nonatomic game whose
distributional evolution is already prescribed by a partial best-response
revision rule. For continuous response maps and $1/2<\lambda<1$, we
give an explicit, injective encoding of complete mean histories that
realizes the natural extension of each compact invariant mean subsystem
within this prescribed evolution. The symbolic conclusion is illustrated
by a Cantor mean subsystem in Example~\ref{ex:full-shift}.

It is worth taking a look at the model first. Let $I=[0,1]$ be the common action space for two populations, indexed by
$i=1,2$. Put $K=I^2$, the space of mean action pairs, and
$X=\PP(I)^2$, the space of pairs of action distributions, where $\PP(I)$
is the space of Borel probability measures on $I$ with its weak topology.
Define the mean map $M:X\to K$ by
\[
 M\mu=\left(\int_I a\,d\mu_1(a),\ \int_I a\,d\mu_2(a)\right),
 \qquad \mu=(\mu_1,\mu_2)\in X.
\]
Let $b:K\to(0,1)^2$ be a continuous best-response map (fixed a priori) and let
$0<\lambda\leq1$ be the revision rate. Write $\delta_a$
for the point mass at $a$. Define $T_{\lambda,b}:X\to X$ and
$H_{\lambda,b}:K\to K$ by
\begin{align}
 T_{\lambda,b}(\mu)_i&=(1-\lambda)\mu_i+\lambda\delta_{b_i(M\mu)},
 \label{eq:T}\\
 H_{\lambda,b}(m)&=(1-\lambda)m+\lambda b(m).
 \label{eq:H}
\end{align}

Wieczorek and Wiszniewska~\cite[Sec.~2]{WieczorekWiszniewska}
consider an update that mixes each current distribution with a
distribution of best replies to the current means. The rule
\eqref{eq:T} is the case of two populations with a common fixed
revision rate and a unique best response in each population.

In the game interpretation, population $i$ is represented by an atomless
probability space $(\Omega_i,\mathcal F_i,\mathbb P_i)$. A measurable
action profile $a_i:\Omega_i\to I$ induces the action distribution
$\mu_i=(a_i)_\#\mathbb P_i$. Explicitly, for every Borel set $B\subseteq I$ we have $\mu_i(B)=\mathbb P_i\{\omega\in\Omega_i:a_i(\omega)\in B\}.$
So, the population measures are atomless, whereas action distributions may have
atoms. The map \(T_{\lambda,b}\) updates each population's action distribution when a fraction \(\lambda\) adopts its best response to the current means and the rest retain their actions, while \(H_{\lambda,b}\) gives the corresponding update of the mean action pair. 
The revising agents are selected independently of their current actions.

The maps in \eqref{eq:T}--\eqref{eq:H} are continuous. Dirac measures
realize every mean pair, so $M$ is onto. Taking means in \eqref{eq:T} gives
\begin{equation}
 M\circ T_{\lambda,b}=H_{\lambda,b}\circ M.
 \label{eq:factor}
\end{equation}
Since $M$ is continuous and onto, it is a factor map.
Put $r=1-\lambda$, $\mu^n=T_{\lambda,b}^{\,n}(\mu^0)$ and
$m^n=M\mu^n$. Iterating \eqref{eq:T} gives
\begin{equation}
 \mu_i^n=r^n\mu_i^0+\lambda\sum_{k=0}^{n-1}r^{n-1-k}
     \delta_{b_i(m^k)},\qquad n\geq1.
 \label{eq:iterate}
\end{equation}
The standing assumption is that $r^0=1$, including when $r=0$.

For background on revision protocols in population games,
see \cite[Chs.~4 and 6]{Sandholm}. Bielawski et al.~\cite{BielawskiEtAl}
study Li--Yorke chaos under multiplicative-weights learning in nonatomic
congestion games.

Boyland, de Carvalho, and Hall~\cite[Thm.~3.1]{Boyland} obtained a
parameterized version of the Barge--Martin construction. Let $E$ be a boundary retract of a compact
manifold $N$ with boundary, and let $(f_t)_{t\in P}$ be a continuous
family of maps $E\to E$, with $P$ compact metric. If the family admits
a continuous family of unwrappings in $N$ and
$f_t^{m+1}(E)=f_t^m(E)$ for every $t\in P$ and a common $m\geq0$,
there is a continuous family of homeomorphisms $F_t:N\to N$ with
invariant compact sets $A_t$ such that $F_t|_{A_t}$ is conjugate to
the natural extension of $f_t$. The sets $A_t$ attract every orbit
starting in the interior of $N$ and vary continuously in the
Hausdorff metric.

These theorems construct ambient homeomorphisms. The Barge--Martin
theorem already applies without an expansion assumption on the interval
map. Other inverse-limit realizations appear in
\cite{MisiurewiczInverse,Arnoux}.

Here, the partial best-response rule fixes the map $T_{\lambda,b}$ in
\eqref{eq:T}, and $M$ remains the projection onto the mean dynamics.
Our contribution is an explicit realization within this prescribed
system. The model-specific step is the recovery of complete mean histories
from action distributions: for $1/2<\lambda<1$, a dominant atom identifies
the latest response, after which the preceding mean and the older
response distribution can be recovered recursively. Thus, on the encoded invariant subsystem, the action
distribution uniquely determines the complete mean history, and the encoding
preserves the given mean projection. More precisely, for every nonempty compact $\Lambda\subset K$
satisfying $H_{\lambda,b}(\Lambda)=\Lambda$, the encoding identifies
the natural extension with the maximal invariant subset of
$M^{-1}(\Lambda)$; see Corollary~\ref{cor:maximal-invariant-set}.
Every distribution whose mean lies in $\Lambda$ approaches this
set exponentially.

\section{Realization of natural extensions}

Let us recall that for a continuous surjection $f:\Lambda\to\Lambda$
on a nonempty compact metric space $\Lambda$, the \emph{inverse limit}
is the space of complete pasts
\[
 \varprojlim(\Lambda,f)
 =\{(z_0,z_{-1},\ldots)\in\Lambda^{\ZZ_{\leq0}}:
       f(z_{-j})=z_{-j+1}\text{ for all }j\geq1\},
\]
with the subspace topology inherited from the product
$\Lambda^{\ZZ_{\leq0}}$. Distinct pasts may lead to the same present
state $z_0$. The \emph{natural extension} is this space with the shift
$(z_0,z_{-1},\ldots)\mapsto(f(z_0),z_0,z_{-1},\ldots)$, whose inverse
drops the first entry. Appending the future $z_j=f^j(z_0)$ for $j\geq1$
gives the equivalent two-sided history formulation used in
Theorem~\ref{thm:main} below.

For a related illustration of the role of past histories in
skew-product dynamics, see Alsed\`a and
Misiurewicz~\cite[Sec.~3]{Alseda}.

For $q\geq2$, let $A_q=\{0,\ldots,q-1\}$ and $\NN=\{0,1,\ldots\}$.
The one-sided and two-sided full shifts $\sigma_+$ and $\sigma$ act
on $\Sigma_q^+=A_q^{\NN}$ and $\Sigma_q=A_q^{\ZZ}$, respectively.
Both spaces have the product topology with $A_q$ discrete.
The shifts are given by $\sigma_+(s)_k=s_{k+1}$ for $k\in\NN$
and $\sigma(s)_k=s_{k+1}$ for $k\in\ZZ$.

\begin{theorem}
\label{thm:main}
Let $b:K \to (0,1)^2$ be continuous and let $1/2<\lambda<1$. Put
$r=1-\lambda$, $H=H_{\lambda,b}$ and $T=T_{\lambda,b}$.
For every nonempty compact $\Lambda\subset K$ with $H(\Lambda)=\Lambda$,
form its natural extension
\begin{equation}
 \wLambda=\{(z_k)_{k\in\ZZ}\in\Lambda^{\ZZ}:
                 H(z_k)=z_{k+1}\text{ for all }k\in\ZZ\}.
 \label{eq:natural-extension}
\end{equation}
with shift $S((z_k)_{k\in\ZZ})=(z_{k+1})_{k\in\ZZ}$.
Then the map $\Pi:\wLambda\to X$ given by
\begin{equation}
 \Pi(\wz)_i=\lambda\sum_{j=1}^{\infty}r^{j-1}\delta_{b_i(z_{-j})},
      \qquad i=1,2,
 \label{eq:Pi}
\end{equation}
is a homeomorphism onto a compact invariant set
$\mathcal K_\Lambda\subset X$, and
\begin{equation}
 M\Pi(\wz)=z_0.
 \label{eq:mean-identity}
\end{equation}
\begin{equation}
 T\Pi=\Pi S.
 \label{eq:intertwining}
\end{equation}
Thus $T|_{\mathcal K_\Lambda}$ is conjugate to the natural extension of
$H|_\Lambda$. If $H|_\Lambda$ is conjugate to the one-sided full shift
on $\Sigma_q^+$, then $T|_{\mathcal K_\Lambda}$ is conjugate to the
two-sided full shift on $\Sigma_q$.
\end{theorem}

Some comments on the hypotheses of Theorem~\ref{thm:main} are in order.

\begin{enumerate}
\renewcommand{\labelenumi}{(\roman{enumi})}
    \item Continuity of $b$ suffices to make $H$, $T$
and $\Pi$ continuous. The theorem covers nonsmooth payoffs and
nonexpanding or nonhyperbolic mean dynamics. The range condition
$b(K)\subset(0,1)^2$ reflects the interpretation as an interior best
response. The same proof works for a continuous $b:K\to K$.
    \item The equality $H(\Lambda)=\Lambda$ supplies full prehistories through
every point of $\Lambda$, and compactness ensures that their space is
compact. For a nonempty compact forward-invariant set $\Lambda$, the
result applies to its invariant core
$\Lambda_\infty=\bigcap_{n\geq0}H^n(\Lambda)$. The sets $H^n(\Lambda)$
are nested, nonempty and compact, so $\Lambda_\infty$ is nonempty and
compact. Continuity of $H$ allows it to commute with this nested
intersection, so $H(\Lambda_\infty)=\Lambda_\infty$.
    \item The two bounds on the revision rate have different roles. Since
$\lambda<1$, we have $r>0$, so the identity
$z_0=rz_{-1}+\lambda b(z_{-1})$ determines $z_{-1}$ once the latest
response is known. The condition $\lambda>1/2$ makes $b_i(z_{-1})$
the location of the unique atom of mass greater than $1/2$ in
coordinate $i$ of \eqref{eq:Pi}.
\end{enumerate}

\begin{proof}[Proof of Theorem~\ref{thm:main}]
\emph{The history space \eqref{eq:natural-extension}.}
Let $d$ be any metric inducing the given topology on $\Lambda$.
For each $k\in\ZZ$, let $\pi_k:\Lambda^{\ZZ}\to\Lambda$,
$\pi_k(z)=z_k$, be the coordinate projection.
The function $p_k(z)=d(H(\pi_k(z)),\pi_{k+1}(z))$ is continuous
in the product topology, since $\pi_k$, $\pi_{k+1}$, $H$, and the
distance function are continuous. Thus $\wLambda=\bigcap_{k\in\ZZ}p_k^{-1}(\{0\})$
is closed in the compact product $\Lambda^{\ZZ}$ and is therefore
compact. This argument works for every compatible metric, and the zero
sets are independent of its choice. Since $H(\Lambda)=\Lambda$,
the restriction $H|_\Lambda$ is onto. Fix any $z_0\in\Lambda$ and
choose $z_{-1}\in\Lambda$ with $H(z_{-1})=z_0$.
Having chosen $z_{-j}\in\Lambda$ for some $j\geq1$, choose
$z_{-(j+1)}$ from the nonempty set
$\{x\in\Lambda:H(x)=z_{-j}\}$.
Surjectivity of $H|_\Lambda$ justifies each step; the predecessors need not be unique.
For $k\geq1$, put $z_k=H^k(z_0)$.
The resulting sequence satisfies $H(z_k)=z_{k+1}$ for every $k\in\ZZ$,
so it is a complete history and $\wLambda$ is nonempty.

The shift $S$ is a homeomorphism of $\wLambda$, with inverse
$(S^{-1}\wz)_k=z_{k-1}$, as is standard for natural extensions;
see \cite[Sec.~2]{Boyland}.

\smallskip
\emph{Definition and continuity of the coding \eqref{eq:Pi}.}
Since $1-r=\lambda$ we have $\lambda\sum_{j=1}^{\infty}r^{j-1}
 =\frac{\lambda}{1-r}=1.$
Thus \eqref{eq:Pi} defines a probability measure in each coordinate.
For $f\in C(I)$ put
\[
 F_{N,i}(\wz)=\lambda\sum_{j=1}^{N}
                 r^{j-1}f(b_i(z_{-j})).
\]
Each $F_{N,i}$ is continuous. The remainder satisfies
\begin{align*}
 \left|\int_I f\,d\Pi(\wz)_i-F_{N,i}(\wz)\right|
 &\leq\lambda\norm{f}_\infty
                    \sum_{j=N+1}^{\infty}r^{j-1}\\*
 &=\lambda\norm{f}_\infty\frac{r^N}{1-r}
 =\norm{f}_\infty r^N.
\end{align*}
This bound is independent of $\wz$. Hence the integrals against every
$f\in C(I)$ are uniform limits of continuous functions, which proves
that $\Pi:\wLambda\to X$ is continuous in the weak topology.

\smallskip
\emph{The mean identity \eqref{eq:mean-identity}.}
The recurrence defining a history is
$z_{k+1}=rz_k+\lambda b(z_k)$. Successive substitutions give
\begin{align*}
 z_0
 &=rz_{-1}+\lambda b(z_{-1})\\
 &=r\bigl(rz_{-2}+\lambda b(z_{-2})\bigr)
                         +\lambda b(z_{-1})\\
 &=r^2z_{-2}+\lambda b(z_{-1})+\lambda r b(z_{-2})\\
 &\;\vdots\\
 &= r^Nz_{-N}
       +\lambda\sum_{j=1}^{N}r^{j-1}b(z_{-j}).
\end{align*}

To verify the induction step, substitute
$z_{-N}=rz_{-N-1}+\lambda b(z_{-N-1})$:
\begin{align*}
 r^Nz_{-N}+\lambda\sum_{j=1}^{N}r^{j-1}b(z_{-j})=r^{N+1}z_{-N-1}
       +\lambda\sum_{j=1}^{N+1}r^{j-1}b(z_{-j}).
\end{align*}
Every coordinate of $z_{-N}\in K$ lies in $[0,1]$, so
$\norm{r^Nz_{-N}}_\infty\leq r^N\to0$. Taking means in
\eqref{eq:Pi} therefore gives, for each $i$,
\begin{align*}
 (M\Pi(\wz))_i
 &=\int_I a\,d\Pi(\wz)_i(a)\\
 &=\lambda\sum_{j=1}^{\infty}r^{j-1}
                       \int_I a\,d\delta_{b_i(z_{-j})}(a)\\
 &=\lambda\sum_{j=1}^{\infty}r^{j-1}b_i(z_{-j})\\
 &=\lim_{N\to\infty}
       \bigl(z_{0,i}-r^Nz_{-N,i}\bigr)
 =z_{0,i}.
\end{align*}
This proves \eqref{eq:mean-identity}. 

\smallskip
\emph{The intertwining relation \eqref{eq:intertwining}.}
Since $(S\wz)_{-j}=z_{1-j}$, we have
\begin{align*}
 \Pi(S\wz)_i
 &=\lambda\sum_{j=1}^{\infty}
             r^{j-1}\delta_{b_i(z_{1-j})}\\
 &=\lambda\delta_{b_i(z_0)}
       +\lambda\sum_{\ell=1}^{\infty}
                     r^\ell\delta_{b_i(z_{-\ell})}\\
 &=\lambda\delta_{b_i(z_0)}
       +r\left(\lambda\sum_{\ell=1}^{\infty}
                     r^{\ell-1}\delta_{b_i(z_{-\ell})}\right)\\
 &=\lambda\delta_{b_i(M\Pi(\wz))}+r\Pi(\wz)_i\\
 &=T(\Pi(\wz))_i.
\end{align*}
The fourth line uses \eqref{eq:mean-identity}. This proves
\eqref{eq:intertwining}.

\smallskip
\emph{Recovery of the complete history, i.e., injectivity of \eqref{eq:Pi}.}
Let $\mu=\Pi(\wz)$, and put $a^{(1)}=b(z_{-1})$.
The first term in coordinate $i$ places mass $\lambda$ at $a_i^{(1)}$.
The sum of the weights of all remaining terms is
$\lambda\sum_{j=2}^{\infty}r^{j-1}
 =\frac{\lambda r}{1-r}=r.$
Consequently,
\[
 \mu_i(\{a_i^{(1)}\})\geq\lambda>\frac12,
 \quad
 \mu_i(\{a\})\leq r<\frac12
 \quad\text{for }a\neq a_i^{(1)}.
\]
Thus $a_i^{(1)}$ is the location of the unique atom of mass greater
than $1/2$. It can be read from $\mu_i$, even if older responses
coincide with it. Hence $\mu$ determines $a^{(1)}$ and $z_0=M\mu$.

Subtracting precisely the mass $\lambda$ at that location gives
\begin{align*}
 \mu_i-\lambda\delta_{a_i^{(1)}}
 &=\lambda\sum_{j=2}^{\infty}
                  r^{j-1}\delta_{b_i(z_{-j})}\\
 &=r\lambda\sum_{\ell=1}^{\infty}
                  r^{\ell-1}\delta_{b_i(z_{-\ell-1})}\\
 &=r\Pi(S^{-1}\wz)_i.
\end{align*}
Here $(S^{-1}\wz)_{-\ell}=z_{-\ell-1}$.
The remainder is positive and has total mass $r$.
Since $r>0$, the recurrence $z_0=rz_{-1}+\lambda a^{(1)}$
and the preceding calculation determine
\begin{align*}
 z_{-1}&=r^{-1}(z_0-\lambda a^{(1)}),\\
 \nu_i^{(1)}
 &:=r^{-1}\bigl(\mu_i-\lambda\delta_{a_i^{(1)}}\bigr)
   =\Pi(S^{-1}\wz)_i.
\end{align*}
Hence $\nu^{(1)}$ is the pair of probability measures encoding the
history one step earlier. Put \(\nu^{(0)}=\mu\). Inductively, suppose that \(\nu^{(k-1)}=\Pi(S^{-(k-1)}\widehat z)\) and \(z_{-(k-1)}\) have already been recovered. The same argument for the dominant atom identifies
$a^{(k)}=b(z_{-k})$ from $\nu^{(k-1)}$.
Applying the subtraction identity to $S^{-(k-1)}\wz$ gives
\[
 \nu_i^{(k-1)}-\lambda\delta_{a_i^{(k)}}
     =r\Pi(S^{-k}\wz)_i.
\]
The mean recurrence and subtraction identity then give
\begin{align*}
 z_{-k}
 &=r^{-1}\bigl(z_{-(k-1)}-\lambda a^{(k)}\bigr),\\
 \nu_i^{(k)}
 &:=r^{-1}\bigl(\nu_i^{(k-1)}-\lambda\delta_{a_i^{(k)}}\bigr)
   =\Pi(S^{-k}\wz)_i.
\end{align*}
This induction recovers every negative coordinate.
The nonnegative coordinates are $z_n=H^n(z_0)$ for $n\geq0$.
If two histories have the same encoding, the reconstruction starts
with the same $\mu$, identifies the same atoms at every step, and
gives the same coordinates at every time. Thus $\Pi$ is injective.

\smallskip
\emph{Conjugacy between $(\wLambda,S)$ and
$(\mathcal K_\Lambda,T|_{\mathcal K_\Lambda})$.}
A continuous bijection from a compact space to a Hausdorff space is
a homeomorphism onto its image. Hence $\Pi$ is a homeomorphism onto
the compact set $\mathcal K_\Lambda:=\Pi(\wLambda)\subset X$.
Using \eqref{eq:intertwining} and $S(\wLambda)=\wLambda$, we obtain
\[
 T(\mathcal K_\Lambda)
 =T(\Pi(\wLambda))
 =\Pi(S(\wLambda))
 =\Pi(\wLambda)
 =\mathcal K_\Lambda.
\]
For $\mu\in\mathcal K_\Lambda$, write $\wz=\Pi^{-1}(\mu)$.
Then
\[
 T\mu=T\Pi(\wz)
     =\Pi(S\wz)
     =\Pi\bigl(S(\Pi^{-1}(\mu))\bigr),
\]
which is precisely $T|_{\mathcal K_\Lambda}=\Pi\circ S\circ\Pi^{-1}$.

\smallskip
\emph{Conjugacy between $(\wLambda,S)$ and $(\Sigma_q,\sigma)$.}
Finally, let $c:\Lambda\to\Sigma_q^+$ be a homeomorphism satisfying
$c\circ(H|_\Lambda)=\sigma_+\circ c$, where $\sigma_+$ is the one-sided
shift. For $\wz\in\wLambda$, let $s_k$ be the first symbol of $c(z_k)$.
Since $c(z_{k+1})=\sigma_+(c(z_k))$, for every $k\in\ZZ$ and $j\geq0$,
\[
 (c(z_k))_j
 =\bigl(\sigma_+^j(c(z_k))\bigr)_0
 =(c(z_{k+j}))_0
 =s_{k+j}.
\]
Thus $c(z_k)=(s_k,s_{k+1},\ldots)$ for every $k\in\ZZ$.
Conversely, each $(s_k)_{k\in\ZZ}\in\Sigma_q$ defines
$z_k=c^{-1}((s_k,s_{k+1},\ldots))$, and these points satisfy
$H(z_k)=z_{k+1}$. The two constructions are
$\wz\mapsto(s_k)_{k\in\ZZ}$ and
$(s_k)_{k\in\ZZ}\mapsto\wz$.
Both constructions are continuous in the product topologies.
Their coordinate maps are respectively
$\wz\mapsto(c(z_k))_0$ and
$s\mapsto c^{-1}((s_{k+j})_{j\geq0})$.
The latter is continuous because the tail map
$s\mapsto(s_{k+j})_{j\geq0}$ has coordinate projections as
its coordinates.
Shifting the history replaces $s_k$ by $s_{k+1}$, so these inverse maps
conjugate $S$ to the two-sided shift $\sigma$.
\end{proof}

\begin{corollary}\label{cor:unique-lift}
Under the hypotheses and notation of Theorem~\ref{thm:main}, the mean identity \eqref{eq:mean-identity} and the intertwining relation \eqref{eq:intertwining} uniquely determine \(\Pi\). No continuity assumption is required.
\end{corollary}

\begin{proof}
Let $J:\wLambda\to X$ satisfy $MJ(\wz)=z_0$ for every
$\wz\in\wLambda$ and $TJ=JS$.
Iterating from $S^{-N}\wz$ and using the mean condition gives
\[
 J(\wz)_i=r^N J(S^{-N}\wz)_i
       +\lambda\sum_{j=1}^N r^{j-1}\delta_{b_i(z_{-j})},
       \qquad i=1,2.
\]
The first term has total mass $r^N\to0$, so taking the weak limit as
$N\to\infty$ and using \eqref{eq:Pi} gives $J(\wz)=\Pi(\wz)$.
\end{proof}

\begin{corollary}
\label{cor:maximal-invariant-set}
Under the hypotheses and notation of Theorem~\ref{thm:main}, put
$Y_\Lambda=M^{-1}(\Lambda)$. Then
\begin{equation}
 \mathcal K_\Lambda=\bigcap_{n\geq0}T^n(Y_\Lambda).
 \label{eq:maximal-invariant-set}
\end{equation}
Hence $\mathcal K_\Lambda$ is the largest subset $A\subseteq Y_\Lambda$
satisfying $T(A)=A$.
\end{corollary}

\begin{proof}
The inclusion from left to right in \eqref{eq:maximal-invariant-set}
follows from $\mathcal K_\Lambda\subseteq Y_\Lambda$ and
$T(\mathcal K_\Lambda)=\mathcal K_\Lambda$. For the converse, $Y_\Lambda$ is nonempty and compact. The factor relation
\eqref{eq:factor}, together with $H(\Lambda)=\Lambda$, gives
$T(Y_\Lambda)\subseteq Y_\Lambda$. Hence the sets
$T^n(Y_\Lambda)$ are nested nonempty compact sets. Their intersection
$C$ satisfies $T(C)\subseteq C$. For every $\mu\in C$, the compact sets
$T^{-1}(\{\mu\})\cap T^n(Y_\Lambda)$ are nonempty and nested; any point
in their intersection is a predecessor of $\mu$ in $C$. Thus $T(C)=C$. Given $\mu^0\in C$, the equality $T(C)=C$ allows us to choose
$\mu^{-j}\in C$ successively so that
$T\mu^{-j}=\mu^{-j+1}$ for every $j\geq1$.
For positive times, put $\mu^k=T^k\mu^0$, $k\geq1$.
This gives a complete orbit $(\mu^k)_{k\in\ZZ}\subseteq C$. The corresponding means $z_k=M\mu^k$ belong to $\Lambda$ and, by
\eqref{eq:factor}, satisfy $H(z_k)=M(T\mu^k)=M\mu^{k+1}=z_{k+1}.$
Hence $\wz=(z_k)_{k\in\ZZ}$ belongs to the natural extension
$\wLambda$ defined in Theorem~\ref{thm:main}. Applying \eqref{eq:iterate} from \(\mu^{-N}\) and letting \(N\to\infty\), the remainder in each coordinate vanishes because its total mass is \(r^N\to0\). Hence \(\mu^0=\Pi(\widehat z)\in\mathcal K_\Lambda\). This proves
\eqref{eq:maximal-invariant-set}. 

Every subset $A\subseteq Y_\Lambda$
with $T(A)=A$ lies in each $T^n(Y_\Lambda)$, proving maximality.
\end{proof}

The following examples illustrate applications of
Theorem~\ref{thm:main}.

Fix $1/2<\lambda<1$. Let $\Lambda$ be a nonempty compact subset of
$[1/3,2/3]^2$ and let $f:\Lambda\to\Lambda$ be continuous and onto.
Prescribe
\[
 b_\Lambda(z)=\frac{f(z)-rz}{\lambda},\qquad z\in\Lambda.
\]
Put $\alpha=(2\lambda-1)/(3\lambda)>0$.
Since $f_i(z),z_i\in[1/3,2/3]$ and $r=1-\lambda$, we have
\[
 \alpha=\frac{1-2r}{3\lambda}
 \leq b_{\Lambda,i}(z)
 =\frac{f_i(z)-rz_i}{\lambda}
 \leq\frac{2-r}{3\lambda}
 =1-\alpha,\qquad i=1,2.
\] The Tietze extension theorem,
applied coordinatewise, gives a continuous $b:K\to[\alpha,1-\alpha]^2$.
Then $H_{\lambda,b}|_\Lambda=f$, and Theorem~\ref{thm:main} realizes the
natural extension of $f$ as a subsystem of $T_{\lambda,b}$.

\begin{example}[Full-shift subsystem]\label{ex:full-shift}
Let
\[
 h(s)=\frac13+\frac13\sum_{j=0}^{\infty}
                         \frac{2s_j}{3^{j+1}},
 \qquad s=(s_j)_{j\geq0}\in\Sigma_2^+,
\]
and put $C=h(\Sigma_2^+)\subset[1/3,2/3]$.
This is the middle-thirds Cantor set rescaled to $[1/3,2/3]$.
The series converges uniformly, so $h$ is continuous.
If two sequences first differ at index $j$, their images are at least
$3^{-j-2}$ apart: the contribution of the differing digit exceeds the
largest possible difference of the remaining tails by that amount.
Thus $h$ is injective and, by compactness, a homeomorphism onto $C$.

Define $g:C\to C$ by
\[
 g(x)=
 \begin{cases}
  3x-\dfrac23,
     &x\in C\cap[1/3,4/9],\\[2pt]
  3x-\dfrac43,
     &x\in C\cap[5/9,2/3].
 \end{cases}
\]
The two pieces of $C$ are disjoint, and the series defining $h$ gives
\[
 h(\sigma_+s)=3h(s)-\frac23(1+s_0)=g(h(s)).
\]
Hence $g$ is continuous and onto, and $h^{-1}$ conjugates $g$ to
the one-sided full binary shift.

Apply the preceding extension construction with
$\Lambda=C\times\{1/2\}$ and $f(x,1/2)=(g(x),1/2)$.
For the resulting maps $H=H_{\lambda,b}$ and $T=T_{\lambda,b}$,
the restriction $H|_\Lambda=f$ is conjugate to $\sigma_+$ via
$c(x,1/2)=h^{-1}(x)$.
The final assertion of Theorem~\ref{thm:main} therefore gives an
invariant Cantor set $\mathcal K_\Lambda$ on which $T$ is conjugate
to the two-sided full binary shift.

More explicitly, a two-sided sequence $s=(s_k)_{k\in\ZZ}$ determines
\[
 z_k(s)=\bigl(h((s_{k+j})_{j\geq0}),\,1/2\bigr)
 \quad\text{and}\quad
 E(s)=\Pi((z_k(s))_{k\in\ZZ}).
\]
The map $E:\Sigma_2\to\mathcal K_\Lambda$ is a homeomorphism and
$T\circ E=E\circ\sigma$. Its second coordinate is always
$E(s)_2=\delta_{1/2}$, since $b_2=1/2$ on $\Lambda$.
Sequences that agree at all nonnegative indices have the same present
mean. If they differ at a negative index, their encoded distributions
are distinct. For instance, take $\lambda=2/3$. Let $s_k=0$ for every $k$,
and let $t_{-1}=1$ with $t_k=0$ for $k\neq-1$.
Both histories have present mean $(1/3,1/2)$, but their means
at time $-1$ are $(1/3,1/2)$ and $(5/9,1/2)$, respectively.
Using $z_0=rz_{-1}+\lambda b(z_{-1})$ and $\lambda=2/3$,
we obtain $b_1(z_{-1}(s))=\frac{1/3-1/9}{2/3}=1/3$
and $b_1(z_{-1}(t))=\frac{1/3-5/27}{2/3}=2/9$. Consequently, $E(s)_1=\delta_{1/3}$, whereas
$E(t)_1$ assigns mass at least $2/3$ to $2/9$.
\end{example}

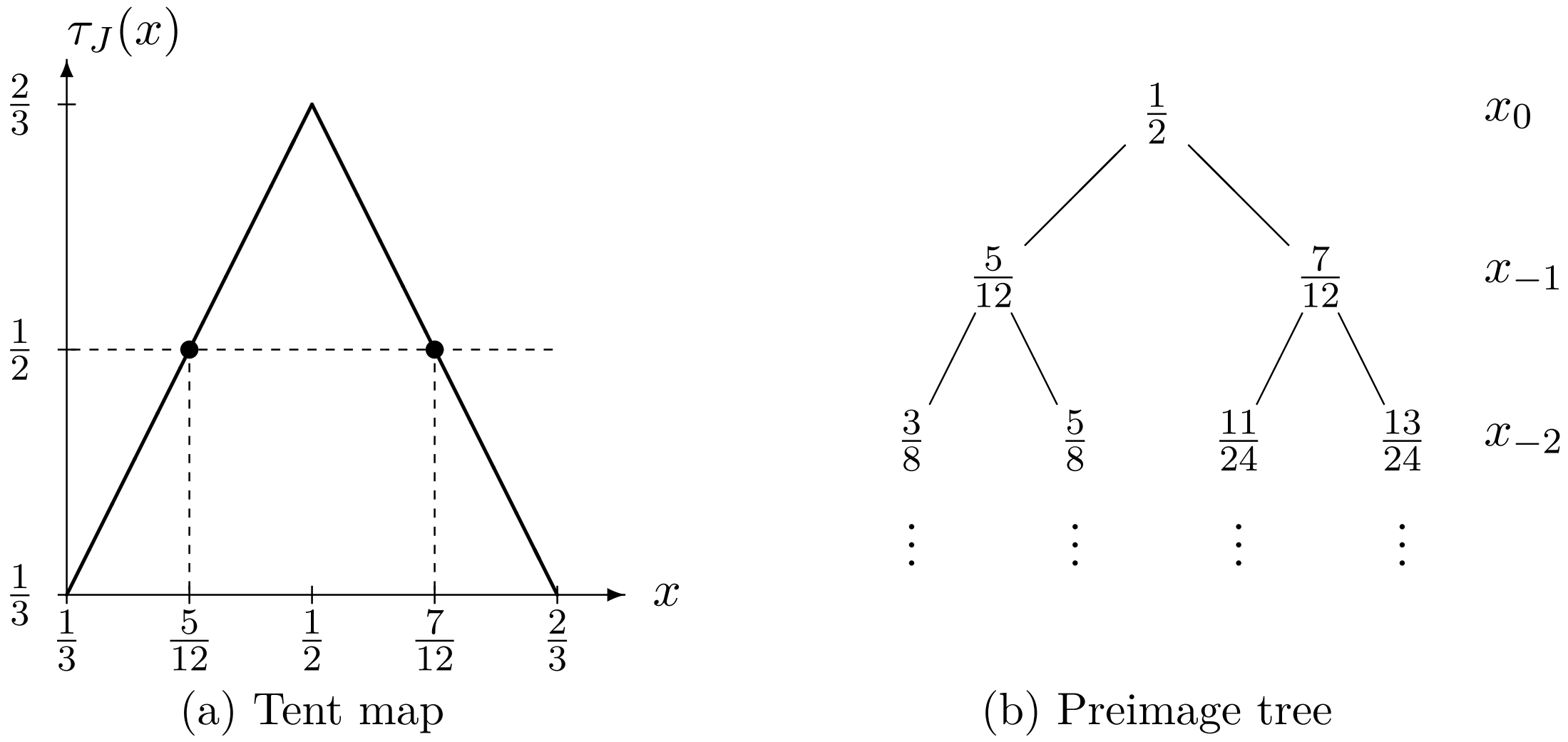
\begin{figure}[htbp]
\centering
\setlength{\unitlength}{1pt}

\resizebox{\linewidth}{!}{%
\begin{picture}(173,159)(-27,-30)
  \thinlines
  \put(-2,0){\vector(1,0){125}}
  \put(0,-2){\vector(0,1){120}}

  \multiput(1,54)(4,0){27}{\line(1,0){2}}
  \multiput(27,1)(0,4){13}{\line(0,1){2}}
  \multiput(81,1)(0,4){13}{\line(0,1){2}}

  \multiput(27,-2)(27,0){4}{\line(0,1){4}}
  \put(-2,54){\line(1,0){4}}
  \put(-2,108){\line(1,0){4}}
  \put(-7,0){\makebox(0,0)[r]{$\tfrac{1}{3}$}}
  \put(-7,54){\makebox(0,0)[r]{$\tfrac{1}{2}$}}
  \put(-7,108){\makebox(0,0)[r]{$\tfrac{2}{3}$}}
  \put(0,-10){\makebox(0,0){$\tfrac{1}{3}$}}
  \put(27,-10){\makebox(0,0){$\tfrac{5}{12}$}}
  \put(54,-10){\makebox(0,0){$\tfrac{1}{2}$}}
  \put(81,-10){\makebox(0,0){$\tfrac{7}{12}$}}
  \put(108,-10){\makebox(0,0){$\tfrac{2}{3}$}}
  \put(129,0){\makebox(0,0)[l]{$x$}}
  \put(0,124){\makebox(0,0)[l]{$\tau_J(x)$}}

  \thicklines
  \put(0,0){\line(1,2){54}}
  \put(54,108){\line(1,-2){54}}
  \put(27,54){\circle*{4}}
  \put(81,54){\circle*{4}}
  \put(54,-26){\makebox(0,0){\small (a) Tent map}}
\end{picture}%
\hspace{10pt}%
\begin{picture}(173,159)(-5,-30)
  \thinlines
  \put(50,77){\line(1,1){22}}
  \put(108,77){\line(-1,1){22}}
  \put(29,42){\line(1,2){10}}
  \put(57,42){\line(-1,2){10}}
  \put(101,42){\line(1,2){10}}
  \put(129,42){\line(-1,2){10}}

  \put(79,106){\makebox(0,0){$\tfrac{1}{2}$}}
  \put(43,70){\makebox(0,0){$\tfrac{5}{12}$}}
  \put(115,70){\makebox(0,0){$\tfrac{7}{12}$}}
  \put(25,34){\makebox(0,0){$\tfrac{3}{8}$}}
  \put(61,34){\makebox(0,0){$\tfrac{5}{8}$}}
  \put(97,34){\makebox(0,0){$\tfrac{11}{24}$}}
  \put(133,34){\makebox(0,0){$\tfrac{13}{24}$}}
  \multiput(25,14)(36,0){4}{\makebox(0,0){$\vdots$}}

  \put(151,106){\makebox(0,0)[l]{$x_0$}}
  \put(151,70){\makebox(0,0)[l]{$x_{-1}$}}
  \put(151,34){\makebox(0,0)[l]{$x_{-2}$}}
  \put(79,-26){\makebox(0,0){\small (b) Preimage tree}}
\end{picture}%
}

\caption{The level $\tau_J(x)=1/2$ has preimages $5/12$ and $7/12$.
Continuing the branches gives distinct complete histories with
present mean $(1/2,1/2)$ and distinct encodings under $\Pi$.}
\label{fig:tent-preimages}
\end{figure}

\begin{example}[Tent map subsystem]\label{ex:connected}
For $J=[1/3,2/3]$, take $\Lambda=J\times\{1/2\}$ and let
$f(x,1/2)=(\tau_J(x),1/2)$, where $\tau_J$ is the full tent map
$t\mapsto 1-|2t-1|$ rescaled from $I$ to $J$. Its inverse limit is
homeomorphic to the bucket-handle continuum
\cite[Example~22, pp.~15--16]{IngramMahavier}, so $\mathcal K_\Lambda$ is
connected. Each $(x,1/2)$ with $1/3<x<2/3$ has two distinct preimages
under $f$. Extending these preimages to complete histories and using the
injectivity of $\Pi$ together with \eqref{eq:mean-identity},
we obtain distinct action distributions with the same present mean.
Figure~\ref{fig:tent-preimages} shows this backward branching for $x=1/2$.
\end{example}

\begin{example}[Sierpi\'nski carpet subsystem]\label{ex:carpet}
Let $\Lambda\subset[1/3,2/3]^2$ be a Sierpi\'nski carpet and let
$f:\Lambda\to\Lambda$ be a homeomorphism. The map
$z\mapsto(f^k(z))_{k\in\ZZ}$ conjugates $f$ to its natural extension.
With $f$ chosen as the Boro\'nski-Oprocha homeomorphism~\cite{BoronskiOprocha}, Theorem~\ref{thm:main} gives an invariant
Sierpi\'nski carpet $\mathcal K_\Lambda$ in the space of action
distributions. The restriction $T_{\lambda,b}|_{\mathcal K_\Lambda}$
is conjugate to $f$ and therefore is topologically mixing with dense
periodic points.

\end{example}

\section{Entropy and periodic points}\label{sec:entropy}

For $\eta,\xi\in\PP(I)$, let $\Gamma(\eta,\xi)$ be the set of
probability measures on $I\times I$ with first marginal $\eta$ and
second marginal $\xi$. We equip $\PP(I)$ with the $1$-Wasserstein
metric $W_1$ and $X$ with the corresponding maximum metric $d_X$,
given by
\[
 W_1(\eta,\xi)=\inf_{\pi\in\Gamma(\eta,\xi)}
    \int_{I\times I}|a-a'|\,d\pi(a,a'),\quad
 d_X(\mu,\nu)=\max_{i=1,2}W_1(\mu_i,\nu_i).
\]
The metric $d_X$ induces the weak topology on $X$, which is compact.
Write $\htop(F)$ for topological entropy and $\Fix(F^n)$ for the set
of points fixed by $F^n$.

\begin{proposition}\label{prop:entropy}
Let $b:K\to(0,1)^2$ be continuous and $0<\lambda\leq1$. Then
\[
\htop(T_{\lambda,b})=\htop(H_{\lambda,b}).
\]
For every $n\geq1$, the mean map restricts to a bijection
\[
M:\Fix(T_{\lambda,b}^{\,n})\longrightarrow\Fix(H_{\lambda,b}^{\,n}).
\]
\end{proposition}

For a map $G$ on a compact metric space $(Y,d)$, put
\[
 d_n^G(x,y)=\max_{0\leq k<n}d(G^kx,G^ky).
\]
For compact $E\subset Y$,
write $h_{\mathrm B}(G,E)$ for its Bowen entropy
\cite[Sec.~1]{Bowen}. The set $E$ need not be invariant.

\begin{proof}
Write $T=T_{\lambda,b}$, $H=H_{\lambda,b}$ and $r=1-\lambda$.
Let $\mu,\nu\in X$ satisfy $M\mu=M\nu=m$.
By virtue of \eqref{eq:factor}, equal means remain equal under iteration.
Since the best response depends only on these means, revising agents in
population \(i\) choose the same action in both trajectories. Consequently, the updates are
\[
\begin{aligned}
(T^{k+1}\mu)_i
 &=r(T^k\mu)_i+\lambda\delta_{b_i(H^k(m))},\\
(T^{k+1}\nu)_i
 &=r(T^k\nu)_i+\lambda\delta_{b_i(H^k(m))}.
\end{aligned}
\]
The last term is identical in both equations,
so the added Dirac masses coincide at every step. For $\eta,\xi\in\PP(I)$ and $a\in I$, convexity of $W_1$
under mixtures gives
 $W_1(r\eta+\lambda\delta_a,\,
     r\xi+\lambda\delta_a)
 \leq rW_1(\eta,\xi).$
Applying this estimate in each coordinate and iterating
\eqref{eq:T} gives
\begin{equation}
 d_X(T^k\mu,T^k\nu)\leq r^k d_X(\mu,\nu)
       \qquad k\geq1,\ M\mu=M\nu.
 \label{eq:contraction}
\end{equation}
On each compact fiber $F_z=M^{-1}(\{z\})$, the Bowen metrics $d_n^T$
therefore equal $d_X$. Indeed, for 
\(\mu,\nu\in F_z\), we have \(M\mu=M\nu=z\), so fiber contraction gives (for $k\geq 1$)
\[
d_X(T^k\mu,T^k\nu)
\leq r^k d_X(\mu,\nu)
\leq d_X(\mu,\nu).
\]
At \(k=0\) we get exactly \(d_X(\mu,\nu)\). Hence
$d_n^T(\mu,\nu)
=d_X(\mu,\nu)$, which implies $h_{\mathrm B}(T,F_z)=0$.
Bowen's factor-entropy inequality \cite[Thm.~17]{Bowen} gives
\[
 \htop(T)\leq\htop(H)+\sup_{z\in K}h_{\mathrm B}(T,F_z)
           =\htop(H).
\]
Since \(M\) is a factor map, the standard monotonicity of topological entropy gives \(h_{\mathrm{top}}(H)\le h_{\mathrm{top}}(T)\).

Now let $z_0\in\Fix(H^n)$. The nonempty fiber $F_{z_0}$ is closed in
the compact metric space $(X,d_X)$, so it is complete. For every $\mu\in F_{z_0}$, the factor relation \eqref{eq:factor} and
$H^n(z_0)=z_0$ give
\[
 M(T^n\mu)=H^n(M\mu)=H^n(z_0)=z_0.
\]
Hence $T^n(F_{z_0})\subseteq F_{z_0}$. Also,
\eqref{eq:contraction} shows that $T^n$ contracts distances there by
a factor of at most $r^n<1$. The Banach fixed-point theorem gives a
unique fixed point $\mu(z_0)$ of $T^n$ in this fiber. Setting $z_j=H^j(z_0)$ and solving
the iterated update \eqref{eq:iterate} at this fixed point yields
\begin{equation}
 \mu_i(z_0)=\frac{\lambda}{1-r^n}\sum_{j=0}^{n-1}
                 r^{n-1-j}\delta_{b_i(z_j)},\qquad i=1,2.
 \label{eq:periodic}
\end{equation}
Conversely, if \(T^n\mu=\mu\), then \(H^n(M\mu)=M(T^n\mu)=M\mu\). Together with the existence and uniqueness of the fixed point in each fiber over \(\operatorname{Fix}(H^n)\), this proves the asserted bijection.
\end{proof}

Under the hypotheses and notation of Theorem~\ref{thm:main}, consider
the invariant subsystem $(\mathcal K_\Lambda,T|_{\mathcal K_\Lambda})$,
where $\mathcal K_\Lambda=\Pi(\wLambda)$ is the set of pairs of action
distributions encoding complete mean histories in $\Lambda$.
Every distribution whose mean lies in $\Lambda$ is attracted to this set:
\[
 \operatorname{dist}_{d_X}(T^n\mu,\mathcal K_\Lambda)
 \leq(1-\lambda)^n, 
 \qquad n\geq0,\ M\mu\in\Lambda,
\]
where $\operatorname{dist}_{d_X}(\mu,A)=\inf_{\eta\in A}d_X(\mu,\eta)$.
Thus, the iterates approach the set of encoded distributions; the dynamics
within that set may remain nonstationary.
Indeed, choose $\nu\in\mathcal K_\Lambda$ with $M\nu=M\mu$, which
exists by Theorem~\ref{thm:main}. Since $T^n\nu\in\mathcal K_\Lambda$,
\eqref{eq:contraction} and $d_X(\mu,\nu)\leq1$ give the estimate.

Uniform contraction also underlies the construction of attracting
invariant graphs in forced systems; see Stark~\cite{Stark}
for background.

\begin{remark}\label{rem:threshold}
For $0<\lambda\leq1/2$, formula \eqref{eq:Pi} still satisfies
$M\Pi(\wz)=z_0$ and $T\Pi=\Pi S$. At full revision, $\lambda=1$, the formula
reduces to $\Pi(\wz)_i=\delta_{z_{0,i}}$, so all histories through
the same mean give the same distributional state.
\end{remark}

\begin{question}\label{ques:threshold}
For $0<\lambda<1/2$, what conditions on $b$ and $\Lambda$ ensure that
$\Pi$ is injective?
\end{question}

\begin{question}\label{ques:half-revision}
At $\lambda=1/2$, can one characterize the continuous response maps $b$
for which the encoding \eqref{eq:Pi} is injective on every
$\widehat\Lambda$ associated with a nonempty compact set
$\Lambda\subset K$ satisfying $H_{1/2,b}(\Lambda)=\Lambda$?
\end{question}

\medskip
\noindent\textbf{Acknowledgments.}
I would like to thank Agnieszka Wiszniewska-Matyszkiel for her helpful comments.


\begin{thebibliography}{99}

\bibitem{Alseda}
\textsc{L. Alsed\`a and M. Misiurewicz}, \textit{Skew product attractors and concavity},
Proc. Amer. Math. Soc. \textbf{143} (2015), 703--716.
\href{https://doi.org/10.1090/S0002-9939-2014-12271-4}
{doi:10.1090/S0002-9939-2014-12271-4}.

\bibitem{Arnoux}
\textsc{P. Arnoux and T. A. Schmidt}, \textit{Natural extensions and Gauss measures for
piecewise homographic continued fractions}, Bull. Soc. Math.
France \textbf{147} (2019), 515--544.
\href{https://doi.org/10.24033/bsmf.2791}{doi:10.24033/bsmf.2791}.

\bibitem{BargeMartin}
\textsc{M. Barge and J. Martin}, \textit{The construction of global attractors},
Proc. Amer. Math. Soc. \textbf{110} (1990), 523--525.
\href{https://doi.org/10.1090/S0002-9939-1990-1023342-1}
{doi:10.1090/S0002-9939-1990-1023342-1}.

\bibitem{BielawskiEtAl}
\textsc{J. Bielawski, T. Chotibut, F. Falniowski, M. Misiurewicz, and G. Piliouras},
\textit{Heterogeneity, reinforcement learning, and chaos in population games},
Proc. Natl. Acad. Sci. USA \textbf{122} (2025), e2319929121.
\href{https://doi.org/10.1073/pnas.2319929121}
{doi:10.1073/pnas.2319929121}.

\bibitem{BoronskiOprocha}
\textsc{J. P. Boro\'nski and P. Oprocha}, \textit{On dynamics of the Sierpi\'nski carpet},
C. R. Math. Acad. Sci. Paris \textbf{356} (2018), 340--344.
\href{https://doi.org/10.1016/j.crma.2018.01.009}
{doi:10.1016/j.crma.2018.01.009}.

\bibitem{Bowen}
\textsc{R. Bowen}, \textit{Entropy for group endomorphisms and homogeneous spaces},
Trans. Amer. Math. Soc. \textbf{153} (1971), 401--414. Erratum
\textbf{181} (1973), 509--510.
\href{https://doi.org/10.1090/S0002-9947-1971-0274707-X}
{doi:10.1090/S0002-9947-1971-0274707-X}.

\bibitem{Boyland}
\textsc{P. Boyland, A. de Carvalho, and T. Hall}, \textit{Inverse limits as attractors in
parameterized families}, Bull. Lond. Math. Soc. \textbf{45}
(2013), 1075--1085.
\href{https://doi.org/10.1112/blms/bdt032}{doi:10.1112/blms/bdt032}.

\bibitem{IngramMahavier}
\textsc{W. T. Ingram and W. S. Mahavier}, \textit{Inverse Limits: From Continua
to Chaos}, Developments in Mathematics 25, Springer, New York, 2012.
\href{https://doi.org/10.1007/978-1-4614-1797-2}
{doi:10.1007/978-1-4614-1797-2}.

\bibitem{MisiurewiczInverse}
\textsc{M. Misiurewicz}, \textit{Embedding inverse limits of interval maps as attractors},
Fund. Math. \textbf{125} (1985), 23--40.
\href{https://doi.org/10.4064/fm-125-1-23-40}
{doi:10.4064/fm-125-1-23-40}.

\bibitem{Sandholm}
\textsc{W. H. Sandholm},
\href{https://mitpress.mit.edu/9780262195874/population-games-and-evolutionary-dynamics/}
{\textit{Population Games and Evolutionary Dynamics}},
MIT Press, Cambridge, MA, 2010.

\bibitem{Stark}
\textsc{J. Stark}, \textit{Regularity of invariant graphs for forced systems},
Ergodic Theory Dynam. Systems \textbf{19} (1999), 155--199.
\href{https://doi.org/10.1017/S0143385799126555}
{doi:10.1017/S0143385799126555}.

\bibitem{WieczorekWiszniewska}
\textsc{A. Wieczorek and A. Wiszniewska}, \textit{A game-theoretic model of social
adaptation in an infinite population}, Appl. Math. (Warsaw)
\textbf{25} (1999), 417--430.
\href{https://doi.org/10.4064/am-25-4-417-43f0}{doi:10.4064/am-25-4-417-430}.
\end{thebibliography}
\end{document}